\documentclass[10pt]{amsart}
\usepackage{tikz-cd}
\usetikzlibrary{arrows.meta}
\usepackage{amssymb}
\usepackage{mathrsfs}
\usepackage[shortlabels]{enumitem}
\usepackage[colorlinks,linkcolor=black,citecolor=black,urlcolor=black]{hyperref}
\usepackage[color = blue!20, bordercolor = black, textsize = tiny]{todonotes}
\usepackage[capitalise]{cleveref}
\usepackage{comment}
\numberwithin{equation}{section}
\newtheorem{thm}[subsection]{Theorem}
\newtheorem{cor}[subsection]{Corollary}
\newtheorem{lem}[subsection]{Lemma}
\newtheorem{prop}[subsection]{Proposition}

\theoremstyle{definition}
\newtheorem{df}[subsection]{Definition}
\newtheorem{rmk}[subsection]{Remark}

\newcommand{\A}{\mathbb{A}}

\newcommand{\F}{\mathbb{F}}
\newcommand{\G}{\mathbb{G}}

\newcommand{\N}{\mathbb{N}}
\renewcommand{\P}{\mathbb{P}}
\newcommand{\Q}{\mathbb{Q}}

\newcommand{\Z}{\mathbb{Z}}

\newcommand{\cC}{\mathcal{C}}
\newcommand{\cD}{\mathcal{D}}

\newcommand{\cO}{\mathcal{O}}

\DeclareMathOperator{\Hom}{Hom}

\newcommand{\colim}{\mathop{\mathrm{colim}}}

\newcommand{\id}{\mathrm{id}}
\newcommand{\ul}{\underline}
\newcommand{\ol}{\overline}

\newcommand{\Cone}{\mathrm{Cone}}

\newcommand{\Sm}{\mathrm{Sm}}
\newcommand{\SmlSm}{\mathrm{SmlSm}}

\newcommand{\red}{\mathrm{red}}

\newcommand{\Adm}{\mathrm{Adm}}

\newcommand{\Sing}{\mathrm{Sing}}

\newcommand{\CSing}{\mathrm{CSing}}

\DeclareMathOperator{\Fun}{Fun}

\DeclareMathOperator{\cofib}{cofib}

\newcommand{\Sh}{\mathrm{Sh}}
\newcommand{\Sp}{\mathrm{Sp}}

\DeclareMathOperator{\map}{map}
\newcommand{\Map}{\operatorname{Map}}

\newcommand{\op}{\mathrm{op}}

\newcommand{\PSh}{\mathrm{PSh}}

\newcommand{\Cube}{\mathrm{Cube}}

\newcommand{\SmAdm}{\mathrm{SmAdm}}
\newcommand{\Log}{\mathrm{\ell og}}

\newcommand{\eff}{\mathrm{eff}}
\newcommand{\logSH}{\mathrm{logSH}}

\newcommand{\SH}{\mathrm{SH}}

\newcommand{\logH}{\mathrm{logH}}

\newcommand{\MS}{\mathrm{MS}}

\newcommand{\Sta}{\mathrm{Sta}}

\newcommand{\sNis}{\mathrm{sNis}}

\newcommand{\Nis}{\mathrm{Nis}}

\begin{document}
\title{Motivic spectra are logarithmic}

\author{Doosung Park}
\address{Department of Mathematics and Informatics, University of Wuppertal, Germany}
\email{dpark@uni-wuppertal.de}
\date{\today}

\begin{abstract}
For every quasi-compact quasi-separated scheme $S$,
we prove that there exists a symmetric monoidal equivalence
\[\mathrm{MS}(S)\simeq \mathrm{logSH}(S).\]
As an application, we prove that every proper smooth motive over a perfect field is $\mathbb{A}^1$-local.

\end{abstract}
\maketitle

\section{Introduction}

The motivic homotopy category $\SH$ due to Morel--Voevodsky \cite{MV,VoeICM} imposes $\A^1$-invariance.
This condition excludes many interesting cohomology theories, e.g., Hodge cohomology, topological cyclic homology, and prismatic cohomology.
There are two different constructions of non $\mathbb{A}^1$-invariant motivic homotopy categories designed to overcome this issue: $\logSH$ due to Binda--Park--{\O}stv{\ae}r \cite{logSH} and $\MS$ (Nisnevich version) due to Annala--Hoyois--Iwasa  \cite{AHI25}.

\medskip

Both these constructions have their own advantages. The interval $\square:=(\P^1,\infty)$ makes $\logSH$ more computationally friendly, and there is an unstable version $\logH$ that admits a simple geometric model.
Moreover,
it is convenient to have log smooth fs log schemes as representable objects.
On the other hand, the definition of \(\mathrm{MS}\) uses fewer axioms and is formulated entirely in terms of schemes, which makes it easier to represent cohomology theories.

\medskip

It has been conjectured that $\logSH$ and $\MS$ are equivalent,
see \cite[Construction~4.0.19]{logSH} and \cite[p.~1956]{Hoy_Oberwolfach}.
Such an equivalence would be beneficial to both $\logSH$ and $\MS$ since it would spread advantages of one category to the other category.

\medskip

Recently,
Chen \cite[Corollary~12.6]{Chen} provided
the proof that the natural functor $\lambda^*\colon \logSH(S)\to \MS(S)$ in \cite[Construction 4.0.19]{logSH}
is fully faithful.
The left adjoint $\lambda_\sharp\colon \MS(S)\to \logSH(S)$ is symmetric monoidal and sends $X_+$ to $X_+$.
In this paper, we obtain a full comparison result:

\medskip

\begin{thm}[Theorem \ref{thm:motivic-log-comparison}]
\label{intro.1}
Let $S$ be a qcqs scheme. Then
\[
\lambda_\sharp\colon\MS(S)\to\logSH(S)
\]
is a symmetric monoidal equivalence.
\end{thm}

The following is an example of spreading advantages of $\logSH$ to $\MS$.
We use the resolution results announced in \cite{Resolution}, for which Lean code was released.
See Appendix \ref{app:resolution-of-singularities} for the precise statements we are using.

\begin{cor}\label{cor:sphere-local}
Let $k$ be a perfect field.
Then for every smooth proper scheme $X$ over $k$,
$X_+\in \MS(k)$ is $\mathbb{A}^1$-local.
\end{cor}
\begin{proof}
This is an immediate consequence of \cite[Theorem 1.1]{loghomotopy}, Theorem \ref{intro.1},
and Remark \ref{b}.
\end{proof}

\subsection*{Notation and conventions}

Until the end of Section~\ref{6}, $S$ is a separated finite-dimensional noetherian scheme.
Let $\Sm_S$ denote the category of qcqs smooth schemes over $S$,
and let $\SmlSm_S$ denote the category of qcqs smooth log smooth fs log schemes over $S$.
For $X\in \SmlSm_S$,
$\partial X$ denotes the boundary,
and $X^\circ:=X\setminus \partial X$ denotes the interior.
For $X\in \Sm_S$,
set $X_+:=\Sigma^\infty X_+\in \MS(S)$,
omitting $\Sigma^\infty$.
A similar convention applies to $X_+\in \logSH(S)$ with $X\in \SmlSm_S$.

\subsection*{Acknowledgements}

This research was conducted in the framework of the DFG-funded research training group GRK 2240: \emph{Algebro-Geometric Methods in Algebra, Arithmetic and Topology}.
We thank Federico Binda for helpful comments on the subject of this paper. We also thank Jens Hornbostel for careful reading and constructive suggestions on the draft of this manuscript.

\subsection*{AI disclosure}

With the author's hints, ChatGPT 6.2-Sol proved Theorem \ref{intro.1} as documented in \href{https://hexagonmath.org/pdf/2612.00199v2}{hexagon:2612.00199v2}.
After that,
with further assistance from AI,
the author fully understood the arguments, completely rewrote the manuscript,
and added a few more things.
AI also helped revise the manuscript.

\section{Review of the logarithm functor}
\label{sec:logarithm}

In this section, we review the definition of the logarithm functor \cite[Definition 5.25]{logSHF1}
\[
\Log\colon\Sh_\Nis(\Sm_S,\Sp)\longrightarrow\Sh_\sNis(\SmlSm_S,\Sp),
\]
which will play a central role in this paper.

We refer to \cite{CLStoric} for toric geometry.
Let $\P^1$ denote the fan in $\Z$ with maximal cones $\Cone(e_1)$
and $\Cone(-e_1)$.
Write $\A^1$, $\P^1-0$, and $\G_m$ for its subfans
generated by $\Cone(e_1)$, $\Cone(-e_1)$, and the zero cone, respectively.
For a fan $\Sigma$ and a scheme $X$, let $\Sigma_X$ denote the associated toric scheme over $X$.

Recall from \cite[Definition~1.2]{logSHF2} that for integers $0\leq r\leq n$, an \emph{$r$-standard subdivision} of $(\P^1)^n$ is a smooth subdivision $\Sigma$ of $(\P^1)^n$ satisfying the following conditions:
\begin{enumerate}
\item[\textup{(i)}]
If a ray $\alpha=(\alpha_1,\ldots,\alpha_n)$ of $\Sigma$ has $\alpha_i>0$ for some $1\leq i\leq r$, then $\alpha=e_i$.
\item[\textup{(ii)}]
$\Cone(e_{r+1},\ldots,e_n)\in\Sigma$.
\end{enumerate}
Let $\Sta_{n,r}$ be the category of $r$-standard subdivisions of $(\P^1)^n$, and let $\Sta'_{n,r}$ be the category of subdivisions of $(\P^1)^n$ satisfying \textup{(i)} and \textup{(ii)}.

\begin{prop}
\label{prop:standard-subdivision-cofinality}
For $0\leq r\leq n$, $\Sta_{n,r}$ and $\Sta_{n,r}'$ are cofiltered,
and the inclusion $\Sta_{n,r}\hookrightarrow\Sta'_{n,r}$ is
cofinal.
\end{prop}
\begin{proof}
Interpret \cite[Propositions~4.7, 4.8]{logSHF1} in terms of fans.
\end{proof}

Consider the category $\Sm_{\F_1}$ in
\cite[Definition B.22]{logSHF1} whose objects are smooth fans and whose
morphisms are morphisms of monoid schemes,
which are more general than morphisms of fans.
There are exactly one (resp.\ two) morphism(s) of fans (resp.\ monoid schemes) $1$ (resp.\ $0$ and $1$) from $\mathrm{pt}$ to $\A^1$,
where $\mathrm{pt}$ denotes the zero fan.
Hence $\mathbb{A}^1$ is an interval object not for the category of fans but for the category of monoid schemes.
This is the reason why we work with monoid schemes.

Consider also the category $\SmlSm_{\F_1}$ in \cite[Definition~C.15]{logSHF1} obtained by imposing strict normal crossing log structures.
The class $\Adm$ of admissible blow-ups in \cite[Definition~2.4]{logSHF1} admits a calculus of right fractions by \cite[Proposition~2.5]{logSHF1}. Also,
\cite[Proposition~3.10]{logSHF1}
implies that $\square:=(\P^1,\infty)$ is an interval object of $\SmlSm_{\F_1}[\Adm^{-1}]$.

In \cite[Construction~3.11]{logSHF1}, we used the simplicial Suslin functor $\Sing^\square$. Here, we use the cubical Suslin functor $\CSing^\square$ of Appendix~\ref{app:cubical-suslin}.

Until the end of Section~\ref{6}, let $S$ be a separated finite-dimensional noetherian scheme. We use the logarithm functor of \cite[Definition~5.21]{logSHF1} on presheaves
\[
\Log\colon \PSh(\Sm_S,\Sp)\longrightarrow \PSh(\SmlSm_S,\Sp).
\]

For $F\in\PSh(\Sm_S,\Sp)$, $X\in\Sm_S$, and $r\geq 0$, we use the formula
\begin{equation}
\label{eq:cubical-logarithm}
\Log F(X\times\square^r)\simeq
\colim_{\ul{1}^m\in\Cube^\op}
\colim_{\Sigma\in\Sta_{m+r,r}^\op}F(\Sigma_X).
\end{equation}
We obtain this formula by replacing the simplicial colimit in \cite[(5.9)]{logSHF1} with the cubical colimit, using the argument of \cite[(4.8)]{logSHF1}.

Recall from \cite[Definition~5.26]{logSHF1} that a Nisnevich sheaf $E$ of spectra on $\Sm_S$ is \emph{logarithmic} if the canonical map
\[
E(X)\xrightarrow{\simeq}\Log E(X\times\square^r)
\]
is an equivalence for every $X\in\Sm_S$ and $r\geq 0$.
By \cite[Proposition~5.28]{logSHF1}, this condition
implies $\Log E\in\logSH^{\eff}(S)$,
where $\logSH^\eff(S)$ can be defined as the full subcategory of $\Sh_{\sNis}(\SmlSm_S,\Sp)$ spanned by those objects that are $(\P^n,\P^{n-1})$-local for all $n\geq 1$ \cite[Corollary 3.4.7]{logSH}.

An object $E\in\MS(S)$ in the sense of \cite{AHI25} is a symmetric $\P^1$-spectrum of Nisnevich sheaves on $\Sm_S$ satisfying elementary blow-up descent. For $X\in\Sm_S$ and $q\in\Z$, set
\[
E^{(q)}(X):=\map_{\MS(S)}\bigl(M_S(X),E(q)\bigr).
\]
We write $E(X)$ for $E^{(0)}(X)$. We also write $X_+$ for $M_S(X)$ and use the notation for pointed schemes to denote their suspension spectra. By \cite[Proposition~5.24]{logSHF1}, the logarithm induces a functor
\[
\Log\colon \MS(S)\longrightarrow
\Sp^\Sigma_{\P^1}\bigl(\Sh_{\sNis}(\SmlSm_S,\Sp)\bigr),
\]
where $\Sp^\Sigma_{\P^1}$ denotes symmetric $\P^1$-stabilization.

We ask whether every $E\in\MS(S)$ is logarithmic, in the sense that the canonical map
\[
E^{(q)}(X)\longrightarrow\Log E^{(q)}(X\times\square^r)
\]
is an equivalence of spectra for every $X\in\Sm_S$, $q\in\Z$, and $r\geq 0$. Here \eqref{eq:cubical-logarithm} implies
\begin{equation}
\label{c.1}
\Log E^{(q)}(X\times\square^r)\simeq
\colim_{\ul{1}^m\in\Cube^\op}
\colim_{\Sigma\in\Sta_{m+r,r}^{\op}} E^{(q)}(\Sigma_X).
\end{equation}

\section{0-logarithmicity}

In this section, we give a condition for the map $E(X)\to\Log E(X)$ to be an equivalence. We will employ $n_\pi$ due to Annala--Hoyois--Iwasa \cite{Hoy_Oberwolfach} as recalled below,
which will be used in various places.
Their idea of working with $n_\pi$-completed $\MS(S)$ inspired the proof of our main theorem.

\begin{df}
For $n\geq 2$,
let $n_\pi\colon 1\to 1$ be the morphism in $\MS(S)$ obtained by desuspending
\[
s_n\colon \P^1/1\to \P^1/1; \quad z\mapsto z^n.
\]

For a fan $\Sigma$,
we have a morphism of fans $s_n\colon \Sigma\to \Sigma$ given by the lattice multiplication by $n$.
Using \eqref{c.1} and taking colimits,
for $X\in \Sm_S$,
we obtain
\[
s_n^*\colon
\Log E(X)\to\Log E(X),
\]
which is possible since $s_n\colon \square\to \square$ preserves $0$, $1$, and $\infty$.
\end{df}

In algebraic topology,
the $n$th power map on the interval $[0,1]\to [0,1]$ induces the identity map on the cohomology groups of a topological space.
This inspires the following result.

\begin{prop}
\label{a.1}
Let $E\in \MS(S)$.
Then for every $X\in \Sm_S$,
\(
s_n^*\colon \Log E(X)\to \Log E(X)
\)
is homotopic to the identity under the canonical map $E(X)\to\Log E(X)$.
\end{prop}
\begin{proof}
Arguing as in \cite[Lemma 4.28]{logSHF1},
it suffices to show that $s_n^*\colon \CSing^\square F \to \CSing^\square F$ is homotopic to the identity for $F\in \PSh(\SmlSm_{\F_1}[\Adm^{-1}],\Sp)$.
Since
\[
\CSing^\square
\colon
\PSh(\SmlSm_{\F_1}[\Adm^{-1}],\Sp)
\to
\PSh(\SmlSm_{\F_1}[\Adm^{-1}],\Sp)[\square^{-1}]
\]
is homotopic to the localization functor $L_\square$ by Proposition \ref{prop:cubical-suslin-localization},
the universal property of $L_\square$ implies
\[
\Map_{F/}
(\CSing^\square F,\CSing^\square F)\simeq *.
\]
This implies the desired claim.
\end{proof}

\begin{lem}
\label{lem:cofiber-nilpotence}
Let $A\xrightarrow{i}B\to C$ be a cofiber sequence in a stable $\infty$-category $\cC$, and let $(f,g,h)$ be an endomorphism of the cofiber sequence.
If two of $f,g,h$ are nilpotent, then so is the third.
\end{lem}
\begin{proof}
After rotating the cofiber sequence, we may assume
that $f^a\simeq 0$ and $h^c\simeq 0$ for some $a,c\geq 1$.
Then $g^c\simeq i  u$ for some $u\colon B\to A$, so $g^{a+c}\simeq g^a  i  u\simeq i  f^a  u\simeq 0$.
\end{proof}

\begin{prop}
\label{a.2}
Let $E\in \MS(S)$, and let $n\geq 2$.
Assume one of the following conditions:
\begin{enumerate}
\item[\textup{(i)}]
$n_\pi\colon E\to E$ is nilpotent,
\item[\textup{(ii)}]
$n_\pi^j-\id \colon E\to E$ is invertible for every $j\geq 1$.
\end{enumerate}
Then for every $X\in \Sm_S$,
we have
\[
E(X)
\xrightarrow{\simeq}
\Log E(X).
\]
\end{prop}
\begin{proof}
Let $F$ be its cofiber.
By Proposition~\ref{a.1},
$s_n^*\colon F\to F$ is invertible.
If we know that $s_n^*$ is nilpotent or $s_n^*-\id$ is invertible on $F$, then $F\simeq 0$.
Hence it suffices to show one of these two claims.

We can write $F$ as a colimit of $G(\Sigma):=E(X\times\Sigma)/E(X)$ for smooth complete fans $\Sigma$.
The multiplication by $n$ on the lattice of $\Sigma$ induces $s_n\colon \Sigma\to \Sigma$.
It suffices to show that $s_n^*$ is nilpotent on $G(\Sigma)$ in the case of (i) and $s_n^*-\id$ is invertible on $G(\Sigma)$ in the case of (ii).

We proceed by induction on the dimension $d$ of $\Sigma$.
The claim is clear if $d=0$,
so assume $d>0$.
If $\Sigma'\to \Sigma$ is a star subdivision, then a blow-up square yields a cartesian square
\[
\begin{tikzcd}
G(\Sigma)\ar[d]\ar[r]&
G(\Delta)\ar[d]
\\
G(\Sigma')\ar[r]&
G(\Delta')
\end{tikzcd}
\]
for some $\Delta$ and $\Delta'$ with dimensions $<d$.
In case \textup{(i)} apply Lemma~\ref{lem:cofiber-nilpotence};
in case \textup{(ii)} apply exactness to $s_n^*-\id$.
Hence by induction, the claim holds for $\Sigma$ if and only if it
holds for $\Sigma'$. Toric weak factorization
\cite[Theorem~A]{zbMATH00963264} reduces the claim to
$\Sigma=(\P^1)^d$.

Then $G(\Sigma)$ is a direct sum of copies of
\(
E(X\times (\P^1/1)^j)
\)
for $j\geq 1$,
so it suffices to show that $s_n^*$ is nilpotent on $E(X\times (\P^1/1)^j)$ in the case of (i) and $s_n^*-\id$ is invertible on $E(X\times (\P^1/1)^j)$ in the case of (ii).
Since we obtain $n_\pi^j$ as a desuspension of $s_n\colon (\P^1/1)^j\to (\P^1/1)^j$,
we have
\[
s_n^*=n_\pi^j
\colon
E(X\times (\P^1/1)^j)
\to
E(X\times (\P^1/1)^j),
\]
where $n_\pi^j$ acts covariantly on $E$.
Now, the wanted claims are consequences of the assumptions (i) and (ii).
\end{proof}

\section{\texorpdfstring{$r$}{r}-logarithmicity}

In this section, we compare $\Log E(X\times\square^{r-1})$ with $\Log E(X\times\square^r)$.

The following is an adaptation of \cite[Lemma 12.2]{Chen}.

\begin{lem}
\label{lem:torus-square-nilpotence}
Let $\Sigma$ be a $d$-dimensional smooth complete fan.
For $a\in\Gamma(S,\cO_S^\times)$ and $v:=(v_1,\ldots,v_d)\in\Z^d$, consider the morphism
\[
v(a)\colon \G_m^d\to\G_m^d;
\quad
(z_1,\ldots,z_d)\mapsto(a^{v_1}z_1,\ldots,a^{v_d}z_d),
\]
which extends to an endomorphism of $\Sigma_S$.
Then
\[
1-v(a^2)\colon(\Sigma_S)_+\to(\Sigma_S)_+
\]
is nilpotent.
\end{lem}
\begin{proof}
We proceed by induction on $d$.
The claim is clear if $d=0$, so assume $d>0$.
Let $\langle a\rangle\colon \P^1/\infty\to\P^1/\infty$ be the morphism induced by $\P^1\to\P^1;\ z\mapsto az$.
By \cite[Proposition~5.2]{Hoy},
we have $\langle a^2\rangle=1$.
If $\Sigma=(\P^1)^d$, then the splitting
\[
(\P^1_+)^{\otimes d}\simeq \bigl(1\oplus \P^1/\infty\bigr)^{\otimes d}
\]
identifies $v(a^2)$ with $\bigotimes_{i=1}^{d}\bigl(1\oplus\langle (a^{v_i})^2\rangle\bigr)$.
Thus $1-v(a^2)=0$ in this case.

For general $\Sigma$, if $\Sigma'\to\Sigma$ is a star subdivision, the blow-up square induces a cartesian square
\[
\begin{tikzcd}
(\Delta'_S)_+ \ar[r] \ar[d] & (\Sigma'_S)_+ \ar[d]\\
(\Delta_S)_+ \ar[r] & (\Sigma_S)_+
\end{tikzcd}
\]
with $\dim\Delta,\dim\Delta'<d$.
By induction and Lemma~\ref{lem:cofiber-nilpotence}, nilpotence is equivalent for $\Sigma$ and $\Sigma'$.
Toric weak factorization \cite[Theorem A]{zbMATH00963264} reduces the claim to the case $\Sigma=(\P^1)^d$.
\end{proof}

The following rewrites a part of \cite[Lemma 12.3]{Chen}.

\begin{lem}
\label{lem:torus-shear-refinement}
Let $\Sigma\in\Sta_{m,r}$, where $m\geq r\geq 0$ and $m\geq 1$.
Then for every $j\geq 1$, there exists $\Delta\in\Sta_{m+1,r}$ refining $\Sigma\times\P^1$ such that the lattice map
\[
g_j\colon \Z^{m+1}\longrightarrow\Z^m;
\quad
(z_1,\ldots,z_m,t)\longmapsto(z_1+2jt,z_2,\ldots,z_m)
\]
induces a fan morphism $\Delta\times_{\P^1}\A^1\to\Sigma$,
where $\Delta\to\P^1$ is the projection onto the last coordinate.
\end{lem}
\begin{proof}
When $m=0$, take $\Delta=\Sigma\times\P^1$.
For $m\geq 1$, consider
\[
\Sigma_+:=
\{\sigma\cap g_j^{-1}(\tau)\mid \sigma\in\Sigma\times\A^1,\ \tau\in\Sigma\}
\]
and glue it to $\Sigma\times(\P^1-0)$ along $\Sigma\times\G_m$ to obtain $\Sigma'$.
By \textup{(i)} and \textup{(ii)}, the cone $\Cone(e_1,\ldots,e_m)$ belongs to $\Sigma$. Since
\[
g_j\bigl(\Cone(e_1,\ldots,e_{m+1})\bigr)=\Cone(e_1,\ldots,e_m),
\]
$\Cone(e_1,\ldots,e_m)$ is also a cone of $\Sigma'$. Hence \textup{(ii)} holds for $\Sigma'$.

Suppose a ray $\alpha$ of $\Sigma_+$ has $\alpha_i>0$ for some $1\leq i\leq r$, and write $\sigma\cap g_j^{-1}(\tau)$ for a cone containing it. The cone $\sigma$ splits off the ray of $e_i$ by \textup{(i)}, as does $\tau$ since the $i$th coordinate of $g_j(\alpha)$ is at least $\alpha_i$. Thus both $e_i$ and $\alpha-\alpha_i e_i$ belong to $\sigma\cap g_j^{-1}(\tau)$. Since $\alpha$ generates a ray of this cone, $\alpha=e_i$. The cones on the other chart already satisfy \textup{(i)}.
Hence $\Sigma'\in\Sta'_{m+1,r}$.
By Proposition~\ref{prop:standard-subdivision-cofinality}, there exists a subdivision $\Delta\to\Sigma'$ such that $\Delta\in\Sta_{m+1,r}$.
By construction, we have the composite $\Delta\times_{\P^1}\A^1\longrightarrow\Sigma_+\xrightarrow{g_j}\Sigma$.
\end{proof}

The following result is the technical crux of this paper,
which adapts \cite[Proof of Proposition 12.4]{Chen}.

\begin{prop}
\label{prop:logarithm-cubical-invariance}
Let $E\in \MS(S)$.
Then for $X\in\Sm_S$ and $r\geq 1$, the morphism
\[
p^*
\colon \Log E(X\times \square^{r-1})
\to
\Log E(X\times \square^r)
\]
induced by the projection $p\colon \square^r\to \square^{r-1}$ forgetting the first coordinate is an equivalence.
\end{prop}
\begin{proof}
Consider
\[
\delta^*\colon \Log E(X\times\square^r)\to\Log E(X\times\square^{r-1}),
\]
where $\delta\colon \square^{r-1}\to\square^r$ is given by
$(z_1,\ldots,z_{r-1})\mapsto(0,z_1,\ldots,z_{r-1})$.
Since $\delta^*p^*\simeq\id$, it suffices to show
$p^*\delta^*\simeq\id$.

For $U=\G_m,\A^1,\P^1-0,\P^1$, set
\[
F(U)=
\colim_{\ul{1}^m\in\Cube^\op}
\colim_{\Sigma\in\Sta_{m+r+1,r}^{\op}}
E(\Sigma_X\times_{\P^1}U).
\]
The morphism $\Sigma_X\to\P^1$ is induced by the composite of $\Sigma\to(\P^1)^r\times(\P^1)^{m+1}$ with the projection onto the last coordinate.
By Zariski descent, there is an induced cofiber sequence
\begin{equation}
\label{eq:torus-action-cofiber}
F(\P^1)\to F(\A^1)\oplus F(\P^1-0)\to F(\G_m).
\end{equation}
For $\Sigma\in\Sta_{m+r+1,r}$, we have a natural morphism
\[
\Sigma_X\times_{\P^1}\G_m\longrightarrow\Sigma'_X\times\G_m,
\]
where $\Sigma'\in\Sta_{m+r,r}$ is the restriction of $\Sigma$ to the lattice $\Z^{m+r}\times\{0\}$.
Hence
\[
F(\G_m)\simeq\Log E(X\times\square^r\times\G_m).
\]

For $\Sigma\in\Sta_{m+r,r}$ and $j\geq 1$, consider $\Delta$ in Lemma~\ref{lem:torus-shear-refinement}.
The fan morphism induces
\[
E(\Sigma_X)\to E(\Delta_X\times_{\P^1}\A^1).
\]
Taking colimits and using that $\Sta_{m+r+1,r}$ is cofiltered, we obtain a morphism
\[
\beta_j^*\colon\Log E(X\times\square^r)\to F(\A^1).
\]
Write $\rho^*$ for the maps from $\Log E(X\times\square^r)$ to $F(\P^1-0)$ and $F(\G_m)$ induced by projection.
Let $u^*$ be the endomorphism of $F(\G_m)$ induced by multiplication of the first torus coordinate by $t^2$, where $t$ is the coordinate on $\G_m$.
Writing $i_0^*$ and $i_1^*$ for evaluation at $t=0$ and $t=1$, respectively, we have
\begin{equation}
\label{eq:torus-action-specializations}
i_0^*\beta_j^*\simeq p^*\delta^*,
\qquad
\beta_j^*|_{\G_m}\simeq (u^*)^j\rho^*,
\qquad
i_1^*\beta_j^*\simeq\id.
\end{equation}
Indeed, at $t=0$ the two compositions act by
\[
\begin{aligned}
(z_1,\ldots,z_{m+r})
&\overset{i_0}{\longmapsto} (z_1,\ldots,z_{m+r},0)
 \overset{\beta_j}{\longmapsto} (0,z_2,\ldots,z_{m+r}),\\
(z_1,\ldots,z_{m+r})
&\overset{p}{\longmapsto} (z_2,\ldots,z_{m+r})
 \overset{\delta}{\longmapsto} (0,z_2,\ldots,z_{m+r}).
\end{aligned}
\]
Over $\G_m$, the two maps act by
\[
\begin{aligned}
(z_1,\ldots,z_{m+r},t)
&\overset{\beta_j}{\longmapsto} (t^{2j}z_1,z_2,\ldots,z_{m+r}),\\
(z_1,\ldots,z_{m+r},t)
&\overset{u^j}{\longmapsto} (t^{2j}z_1,z_2,\ldots,z_{m+r},t)
 \overset{\rho}{\longmapsto} (t^{2j}z_1,z_2,\ldots,z_{m+r}).
\end{aligned}
\]
At $t=1$ the multiplier $t^{2j}$ is $1$.
We also have $i_1^*\rho^*\simeq\id$.

For $\Sigma\in\Sta_{m+r,r}$, consider the structure morphism $f\colon X\times\G_m\to S$.
We have
\begin{equation}
\label{eq:torus-action-mapping-spectrum}
E(X\times\Sigma\times\G_m)
\simeq
\map_{\MS(X\times\G_m)}
\bigl((X\times\Sigma\times\G_m)_+,f^*E\bigr).
\end{equation}

By \eqref{eq:torus-action-specializations} and Lemma~\ref{lem:torus-square-nilpotence}, $1-u^*$ is nilpotent on the right-hand side of \eqref{eq:torus-action-mapping-spectrum}, hence on $E(X\times\Sigma\times\G_m)$.
It follows that
\[
\colim\bigl(F(\G_m)\xrightarrow{1-u^*}F(\G_m)\xrightarrow{1-u^*}\cdots\bigr)\simeq 0.
\]
Thus $1-u^*$ acts locally nilpotently on $\pi_a F(\G_m)$ for each $a$.

Let $x\in\pi_a\Log E(X\times\square^r)$, and put $\bar{x}:=\rho^*(x)\in\pi_a F(\G_m)$.
Then $(1-u^*)^N\bar{x}=0$ for some $N\geq 1$.
By \eqref{eq:torus-action-specializations} and the binomial formula, the element
\[
\left(\sum_{j=1}^N(-1)^{j+1}\binom Nj\beta_j^*(x),\,\rho^*(x)\right)
\]
of $\pi_a F(\A^1)\oplus\pi_a F(\P^1-0)$ maps to zero under the difference of the restrictions to $\pi_a F(\G_m)$.
Thus \eqref{eq:torus-action-cofiber} yields a class $\tilde{x}\in\pi_a F(\P^1)$ mapping to this element.
By \eqref{eq:torus-action-specializations} and $\sum_{j=1}^N(-1)^{j+1}\binom Nj=1$, we obtain
\[
i_0^*\tilde{x}=p^*\delta^*x,
\qquad
i_1^*\tilde{x}=x.
\]
Put
\[
Q_m:=\colim_{\Sigma\in \Sta_{m+r,r}^\op} E(X\times \Sigma).
\]
Then
\[
F(\P^1)
=
\colim_{\ul{1}^m\in \Cube^\op} Q_{m+1},
\qquad
\Log E(X\times\square^r)
=
\colim_{\ul{1}^m\in \Cube^\op} Q_{m},
\]
Applying Lemma~\ref{lem:cubical-endpoints} to $Q$, the maps
\[
i_0^*,i_1^*\colon F(\P^1) \rightrightarrows \Log E(X\times\square^r)
\]
are homotopic.
Therefore $p^*\delta^*x=x$ for every homotopy class $x$.
Together with $\delta^*p^*\simeq\id$, this shows that $p^*$ and $\delta^*$ are equivalences.
\end{proof}

\section{\texorpdfstring{$n_\pi$}{n-pi}-invertibility}

We begin with a toric dualizability.

\begin{prop}
Let $\Sigma$ be a smooth complete fan.
Then $\Sigma_{S+}\in \MS(S)$ is dualizable.
\end{prop}
\begin{proof}
Arguing as in Proof of Lemma \ref{lem:torus-square-nilpotence},
we reduce to showing $(\P_+^1)^d$ is dualizable for every $d$,
which is clear.
\end{proof}

We introduce notation to abbreviate some of the arguments.

\begin{df}
For $r\geq 0$, define the objects
\[
\Log_{[r]}^\vee:=
\colim_{\ul{1}^m\in\Cube^\op}
\colim_{\Sigma\in\Sta_{m+r,r}^{\op}} (\Sigma_{S+})^\vee,
\qquad
\ol{\Log}_{[r]}^\vee:=\cofib\bigl(1\to\Log_{[r]}^\vee\bigr)
\]
of $\MS(S)$,
where $(\Sigma_{S+})^\vee$ denotes the dual of $\Sigma_{S+}$.
The map from $1$ is induced by dualizing the structure maps $M_S(\Sigma_S)\to 1$.
\end{df}

\begin{prop}
\label{prop:logarithm-motive}
Let $E\in\MS(S)$. For $X\in\Sm_S$ and $r\geq 0$, we have
\[
\Log E(X\times\square^r)\simeq
\map_{\MS(S)}\bigl(X_+,E\otimes\Log_{[r]}^\vee\bigr)
\]
and
\[
\cofib\bigl(E(X)\to\Log E(X\times\square^r)\bigr)
\simeq
\map_{\MS(S)}\bigl(X_+,E\otimes\ol{\Log}_{[r]}^\vee\bigr).
\]
\end{prop}
\begin{proof}
In \eqref{eq:cubical-logarithm}, duality identifies $E(\Sigma_X)$ with
$\map_{\MS(S)}\bigl(X_+,E\otimes ((\Sigma_S)_+)^\vee\bigr)$.
Since $X_+$ is compact, we can take the colimits inside the mapping spectrum. The cofiber formula follows by exactness.
\end{proof}

\begin{prop}
\label{prop:logarithm-motive-npi}
For $n\geq 2$ and $r\geq 0$, the endomorphism
\[
n_\pi\colon \ol{\Log}_{[r]}^\vee\longrightarrow\ol{\Log}_{[r]}^\vee
\]
is invertible.
\end{prop}
\begin{proof}
Put $Q_n:=\cofib(n_\pi\colon 1\to 1)$. Consider the induced morphism of fiber sequences
\[
\begin{tikzcd}[column sep=large]
1 \ar[r,"n_\pi"] \ar[d,"n_\pi"'] &
1 \ar[r,"i"] \ar[d,"n_\pi"'] &
Q_n \ar[r,"\partial"] \ar[d,"g"'] &
\Sigma 1 \ar[d,"n_\pi"] \\
1 \ar[r,"n_\pi"] &
1 \ar[r,"i"] &
Q_n \ar[r,"\partial"] &
\Sigma 1,
\end{tikzcd}
\]
where $g:=n_\pi$. Since
$\partial g\simeq n_\pi\partial\simeq 0$, there is a morphism $h\colon Q_n\to 1$ such that $g\simeq ih$. Then
\[
g^2\simeq gih\simeq in_\pi h\simeq 0.
\]
Thus $n_\pi$ acts nilpotently on $Q_n$.

Proposition~\ref{a.2} and repeated applications of Proposition~\ref{prop:logarithm-cubical-invariance} yields
\[
Q_n^{(q)}(X)\xrightarrow{\simeq}\Log Q_n^{(q)}(X\times\square^r)
\]
for every $X\in\Sm_S$, $r\geq 0$, and $q\in\Z$.
Hence $\ol{\Log}_{[r]}^\vee\otimes Q_n\simeq 0$, which proves the claim.
\end{proof}

\section{Interacting with the Hopf map}
\label{6}

Put $T:=\P^1/1$. Hoyois \cite[\S\,2]{Hoy} defined the non-$\A^1$-invariant Hopf map of 
\[
\eta\colon\Sigma^{-1}T\to 1.
\]
Let us review its construction.
Consider the induced fiber sequence
\begin{equation}
\label{eq:hopf-fiber}
\G_m/1
\longrightarrow
\A^1/1\oplus(\P^1-0)/1
\longrightarrow
T.
\end{equation}
By \cite[Corollary~4.11]{AHI25}, the second morphism is canonically nullhomotopic. Thus
\begin{equation}
\label{eq:hopf-splitting}
\G_m/1\simeq
\A^1/1\oplus(\P^1-0)/1\oplus\Sigma^{-1}T.
\end{equation}
Under this decomposition, the boundary $\partial\colon\Sigma^{-1}T\to\G_m/1$ is the inclusion of the third summand. Let $r\colon\G_m/1\to\Sigma^{-1}T$ be the projection onto that summand. Then $r\partial\simeq\id$.
Let $\mu$ be the multiplication on $\G_m/1$.
Desuspending the composite
\[
\Sigma^{-1}T\otimes\Sigma^{-1}T
\xrightarrow{\partial\otimes\partial}
\G_m/1\otimes\G_m/1
\xrightarrow{\mu}
\G_m/1
\xrightarrow{r}\Sigma^{-1}T
\]
yields $\eta\colon\Sigma^{-1}T\to 1$.

For a unit $a\in \Gamma(S,\cO_S^\times)$,
Hoyois \cite[\S 3]{Hoy} defined $[a]\colon 1\to \Sigma^{-1} T$,
which is given by the composite $1\xrightarrow{a} \G_{m+}\to \G_m/1\xrightarrow{r} \Sigma^{-1} T$.

\begin{lem}
\label{lem:hopf-two}
We have $2_\pi\eta\simeq 0\colon\Sigma^{-1}T\to 1$.
\end{lem}
\begin{proof}
For $n\geq 2$, the power map $s_n\colon\P^1\to\P^1$, $z\mapsto z^n$,
preserves $\A^1$, $\P^1-0$, $\G_m$, and the base point $1$.
It therefore induces a morphism of fiber sequences in \eqref{eq:hopf-fiber}
\[
\begin{tikzcd}
\G_m/1 \ar[r] \ar[d,"s_n"'] &
\A^1/1\oplus(\P^1-0)/1 \ar[r] \ar[d,"s_n"'] &
T \ar[d,"n_\pi"] \ar[r,"\partial"]&
\Sigma\G_m/1\ar[d,"s_n"]\\
\G_m/1 \ar[r] &
\A^1/1\oplus(\P^1-0)/1 \ar[r] &
T\ar[r,"\partial"]& \Sigma \G_m/1.
\end{tikzcd}
\]
Naturality of the boundary implies $\partial n_\pi\simeq s_n\partial$, hence
\begin{equation}
\label{eq:hopf-power}
n_\pi\simeq r\partial n_\pi\simeq rs_n\partial
\end{equation}
as endomorphisms of $\Sigma^{-1}T$.

Let $t$ be the coordinate on $\G_m$ and $f\colon\G_m\to S$ the structure morphism.
In $\MS(\G_m)$, we have the morphism $[t^n]\colon 1\to \Sigma^{-1}T$.
Under the adjunction $f_\sharp\dashv f^*$, $[t^n]$ corresponds to the composite
\[
f_\sharp 1\simeq\G_{m+}
\xrightarrow{s_n}\G_{m+}
\longrightarrow\G_m/1
\xrightarrow{r}\Sigma^{-1}T.
\]
Under the splitting $\G_{m+}\simeq1\oplus\G_m/1$, this is the map $(0,rs_n)$.

By \cite[Lemma~3.2 and Proposition~5.2]{Hoy},
$\eta[t^2]=\langle t^2\rangle-1=0$ in $\MS(\G_m)$.
Taking the adjoint under $f_\sharp\dashv f^*$ and restricting to the reduced summand yields
$\eta rs_2\simeq 0$. It follows from \eqref{eq:hopf-power} that $2_\pi\eta\simeq\eta 2_\pi\simeq\eta rs_2\partial\simeq 0$.
\end{proof}

\begin{lem}
\label{lem:hopf-power-difference}
For $n\geq 2$, there exists a map $b_n\colon 1\to\Sigma^{-1}T$ such that
$n_\pi-n\simeq\eta b_n$.
\end{lem}
\begin{proof}
Hoyois \cite[Theorem 3.4(i)]{Hoy} proved the identity
\[
[ab]=[a]+[b]+(\eta\otimes\id)\circ([a]\otimes[b])
\]
for units $a$ and $b$. The last term is the composite of
$[a]\otimes[b]\colon 1\to\Sigma^{-1}T\otimes\Sigma^{-1}T$ with
$\eta\otimes\id\colon\Sigma^{-1}T\otimes\Sigma^{-1}T\to\Sigma^{-1}T$.

Let $t$ and $f$ be as in the proof of Lemma~\ref{lem:hopf-two}. Applying the identity to $t^j$ and $t$ and summing over $1\leq j<n$ yields
\[
[t^n]-n[t]
=(f^*\eta\otimes\id)\circ
\sum_{j=1}^{n-1}([t^j]\otimes[t]).
\]
Under the adjunction $f_\sharp\dashv f^*$, restrict this identity to the reduced summand $\G_m/1$ of $f_\sharp 1$ and precompose with $\partial$. By the description of the adjoint of $[t^n]$, we obtain
\[
r(s_n-n)\partial
\simeq(\eta\otimes\id)b_n'\colon\Sigma^{-1}T\longrightarrow\Sigma^{-1}T,
\]
where $b_n'\colon\Sigma^{-1}T\to\Sigma^{-1}T\otimes\Sigma^{-1}T$ is obtained from the adjoint of $\sum_{j=1}^{n-1}([t^j]\otimes[t])$ by the same restriction and precomposition. By \eqref{eq:hopf-power} and $r\partial\simeq\id$, this implies
\[
n_\pi-n \simeq(\eta\otimes\id)b_n'.
\]
Tensoring on the right with $(\Sigma^{-1}T)^{-1}$ yields $n_\pi-n\simeq\eta b_n$, with $b_n$ the desuspension of $b_n'$.
\end{proof}

\begin{prop}
\label{prop:reduced-logarithm-vanishes}
For $r\geq 0$, we have $\ol{\Log}_{[r]}^\vee\simeq 0$ in $\MS(S)$.
\end{prop}
\begin{proof}
By Proposition~\ref{prop:logarithm-motive-npi}, $n_\pi$ acts invertibly on $\ol{\Log}_{[r]}^\vee$ for every $n\geq 2$. Since $2_\pi\eta\simeq 0$ by Lemma~\ref{lem:hopf-two}, the map
\[
\eta\colon
\ol{\Log}_{[r]}^\vee\otimes\Sigma^{-1}T\longrightarrow\ol{\Log}_{[r]}^\vee
\]
is nullhomotopic. Lemma~\ref{lem:hopf-power-difference} then implies $n_\pi\simeq n$ on $\ol{\Log}_{[r]}^\vee$. Hence all positive integers act invertibly on $\ol{\Log}_{[r]}^\vee$, so $\ol{\Log}_{[r]}^\vee\otimes 1_\Q\simeq\ol{\Log}_{[r]}^\vee$, where $1_\Q$ is the rationalization of the unit.

It suffices to show that $2_\pi^j-1$ is invertible on $1_\Q$ for every $j\geq 1$. Indeed, we thus may apply Proposition~\ref{a.2} to every twist $1_\Q(q)$. Iterating Proposition~\ref{prop:logarithm-cubical-invariance} then yields
\[
1_\Q^{(q)}(X)\xrightarrow{\simeq}\Log 1_\Q^{(q)}(X\times\square^r)
\]
for all $X\in\Sm_S$, $q\in\Z$, and $r\geq 0$.
Proposition~\ref{prop:logarithm-motive} implies $\ol{\Log}_{[r]}^\vee\otimes 1_\Q\simeq 0$.

By Lemmas~\ref{lem:hopf-two} and~\ref{lem:hopf-power-difference}, we have
\[
2_\pi(2_\pi-2)\simeq 2_\pi\eta b_2\simeq 0.
\]
Thus $(2_\pi^j)^2\simeq 2^j 2_\pi^j$,
so on $1_\Q$ we have
\[
(2_\pi^j-1)\left(\frac{2_\pi^j}{2^j-1}-1\right)\simeq 1.
\]
Hence $2_\pi^j-1$ is invertible on $1_\Q$, as required.
\end{proof}

\section{Comparison}
\label{sec:comparison}

Let $(S_i)_{i\in I}$ be a cofiltered inverse system of qcqs schemes with affine transition morphisms and set $S=\lim_{i\in I}S_i$. By \cite[Propositions~3.1.4 and~3.1.6]{logSH}, base change induces an equivalence
\[
\colim_{i\in I^\op}\SmlSm_{S_i}\simeq\SmlSm_S.
\]
Taking presheaves and imposing strict Nisnevich descent and $(\P^n,\P^{n-1})$-invariance for all $n\geq 1$ yields
\[
\Sh_{\sNis}(\SmlSm_S,\Sp)[(\P^\bullet,\P^{\bullet-1})^{-1}]
\simeq
\lim_{i\in I}\Sh_{\sNis}(\SmlSm_{S_i},\Sp)[(\P^\bullet,\P^{\bullet-1})^{-1}].
\]
The transition functors in the limit are given by restriction along base change. Stabilizing with respect to $\P^1$ yields
\[
\logSH(S)\simeq\lim_{i\in I}\logSH(S_i).
\]
A similar argument yields
\(
\MS(S)\simeq\lim_{i\in I}\MS(S_i).
\)

The functor $\Sm_S\to\SmlSm_S$; $X\mapsto X$
induces a colimit preserving symmetric monoidal functor
\[
\lambda_\sharp\colon \MS(S)\longrightarrow\logSH(S).
\]
Write $\lambda^*\colon \logSH(S)\to \MS(S)$ for its right adjoint,
which is fully faithful by \cite[Corollary~12.6]{Chen}.
Now, we prove our main theorem:

\begin{thm}
\label{thm:motivic-log-comparison}
Let $S$ be a qcqs scheme. Then $\lambda_\sharp\colon\MS(S)\to\logSH(S)$ is a symmetric monoidal equivalence.
\end{thm}
\begin{proof}
By Zariski descent and continuity, we reduce to the case where $S$ is a separated finite-dimensional noetherian scheme. 

Let $E\in\MS(S)$. Propositions~\ref{prop:logarithm-motive} and~\ref{prop:reduced-logarithm-vanishes}, applied to each twist $E(q)$, show that $E$ is logarithmic. By \cite[Proposition~5.28, Theorem~8.8, Corollary~8.9]{logSHF1}, we have $\Log E\in\logSH(S)$, and the unit $E\to\lambda^*\lambda_\sharp E$ is identified with $E\to\lambda^*\Log E$. This map is an equivalence by logarithmicity, so $\lambda_\sharp$ is fully faithful.

For essential surjectivity, it suffices to show that the $X_+$ with $X\in\Sm_S$ generate $Y_+$ for every $Y\in\SmlSm_S$ under colimits and desuspensions. We can work Zariski locally on $Y$. Repeated applications of the Gysin sequence \cite[Theorem~7.5.4]{logDM} and induction on $\dim Y$ conclude the proof.
\end{proof}

\appendix
\section{The cubical Suslin construction}
\label{app:cubical-suslin}

Let $\Cube$ denote the cube category. Its objects are symbols $\ul{1}^n$ for $n\in\N$. Its morphisms are generated by
\[
\begin{aligned}
\delta_{i,\varepsilon}&\colon \ul{1}^n\to \ul{1}^{n+1}
&&\text{for } 1\leq i\leq n+1 \text{ and } \varepsilon=0,1,\\
p_i&\colon \ul{1}^n\to \ul{1}^{n-1}
&&\text{for } 1\leq i\leq n,
\end{aligned}
\]
with the cubical identities.

\begin{lem}
\label{lem:cubical-endpoints}
Let $Q\colon\Cube^\op\to\cD$ be a cubical object in an $\infty$-category $\cD$ with colimits.
Then the two maps
\[
\delta_0^*,\delta_1^*\colon
\colim_{\ul{1}^m\in\Cube^\op} Q(\ul{1}^{m+1})
\rightrightarrows
\colim_{\ul{1}^m\in\Cube^\op} Q(\ul{1}^m)
\]
are homotopic, where for $\varepsilon=0,1$ the map $\delta_\varepsilon^*$ is induced by
$\delta_{m+1,\varepsilon}\colon \ul{1}^m\to\ul{1}^{m+1};\ z\mapsto(z,\varepsilon)$.
\end{lem}
\begin{proof}
For every $m$, consider the canonical morphism
\[
q_m\colon Q(\ul{1}^m)\to
\colim_{\ul{1}^i\in\Cube^\op} Q(\ul{1}^i).
\]
By the definition of colimits, for every morphism $f\colon\ul{1}^m\to\ul{1}^n$ we have
\[
q_m f^*\simeq q_n\colon Q(\ul{1}^n)\to
\colim_{\ul{1}^i\in\Cube^\op} Q(\ul{1}^i).
\]
In particular,
\[
q_m\delta_{m+1,0}^*\simeq q_{m+1}\simeq q_m\delta_{m+1,1}^*
\colon Q(\ul{1}^{m+1})\to
\colim_{\ul{1}^i\in\Cube^\op} Q(\ul{1}^i).
\]
Taking colimits on the left-hand side yields the desired homotopy.
\end{proof}

Let $\cC$ be an $\infty$-category with finite products, and let $I$ be an interval object of $\cC$ in the sense that it is equipped with morphisms
\[
i_0,i_1\colon *\rightrightarrows I,
\qquad
\mu\colon I\times I\to I
\]
satisfying
\[
\mu (\id\times i_0)\simeq i_0  p,
\qquad
\mu (\id\times i_1)\simeq \id,
\]
where $p\colon I\to *$ is the terminal morphism.
Let $\cD$ be an $\infty$-category with colimits.
For a presheaf $F$ on $\cC$ with values in $\cD$,
we define
\[
\CSing^I F(X):=\colim_{\ul{1}^n\in\Cube^\op} F(X\times I^n).
\]

\begin{lem}
\label{lem:cubical-suslin-local}
Let $F$ be a presheaf on $\cC$ with values in $\cD$.
Then $\CSing^I F$ is $I$-local.
\end{lem}
\begin{proof}
Let $X\in\cC$. Then the commutative diagram
\[
\begin{tikzcd}[column sep=large]
\CSing^I F(X\times I)
  \ar[r, "\mu^*"]
  \ar[rr, bend left=15, "p^* i_0^*"]
  \ar[rr, bend right=15, "\id"']
&
\CSing^I F(X\times I\times I)
  \ar[r, shift left, "\delta_0^*"]
  \ar[r, shift right, "\delta_1^*"']
&
\CSing^I F(X\times I)
\end{tikzcd}
\]
yields $p^*i_0^*\simeq \id$, where we use $\delta_0^*\simeq\delta_1^*$ obtained by Lemma~\ref{lem:cubical-endpoints}.
Since $i_0^*  p^*\simeq (p  i_0)^*\simeq \id$, we conclude.
\end{proof}

Set $\PSh(\cC,\cD):=\Fun(\cC^\op,\cD)$.
Let
\(
L_I\colon\PSh(\cC,\cD)\to\PSh(\cC,\cD)[I^{-1}]
\)
denote the $I$-localization functor.

\begin{prop}
\label{prop:cubical-suslin-localization}
We have $L_I\simeq \CSing^I\colon \PSh(\cC,\cD)\to \PSh(\cC,\cD)[I^{-1}]$.
\end{prop}
\begin{proof}
It suffices to show that $L_I F\to L_I\CSing^I F$ is an equivalence for every $F\in\PSh(\cC,\cD)$, since $L_I\CSing^I F\simeq \CSing^I F$ by Lemma~\ref{lem:cubical-suslin-local}.
For this, it suffices to show that
\[
F\to \ul{\Hom}(I,F)
\]
is an equivalence after applying $L_I$.
Argue as in \cite[Lemma~3.7 in \S\,2]{MV} to conclude.
\end{proof}

\section{Resolution of singularity assumptions in logarithmic motivic homotopy theory}
\label{app:resolution-of-singularities}

Throughout this appendix,
$k$ is a perfect field,
and assume that every fs log scheme is separated.
We discuss how to modify the arguments in
\cite{logDM,logSH,logslice,loghomotopy} so that the announced results \cite{Resolution} on resolution of
singularities suffice. It seems that the assumption in
\cite[Definition~7.6.3(2)]{logDM} is still unknown if
$\operatorname{char} k>0$.

We assume that the following claims hold.
\begin{itemize}
\item[(LR)] For a dense open immersion $U\to X$ of reduced finite type
  $k$-schemes such that $U$ is smooth, there exists a blow-up
  $f\colon Y\to X$ such that $f^{-1}(U)\to U$ is an isomorphism and
  $Y\setminus f^{-1}(U)$ is a strict normal crossing divisor.
\item[(ER)] Let $X\in\SmlSm_k$, and let $Z\to X$ be a strict closed
  immersion of fs log schemes such that $Z^\circ$ is smooth and dense in
  $Z$. Then there exists an admissible blow-up $f\colon Y\to X$ in
  $\SmlSm_k$ such that $f$ is an isomorphism outside $Z\cap\partial X$
  and the strict transform $W$ of $Z$ is smooth and has strict normal
  crossings with $\partial Y$.
\item[(WF)] Let $f\colon Y\to X$ be a projective admissible blow-up in
  $\SmlSm_k$. Then there exist projective admissible blow-ups along
  smooth centers
  \[
  Y=Y_n\longrightarrow X_n\longleftarrow\cdots
    \longleftarrow Y_1\longrightarrow X_1\longleftarrow Y_0
    \longrightarrow X_0=X.
  \]
\end{itemize}
Here, LR, ER, and WF stand for log resolution, embedded resolution, and
weak factorization. Note that \cite[Theorem~A]{Resolution} implies (LR), \cite[Theorem~K(i)]{Resolution} implies (ER), and \cite[Theorem~J(iv), Section~II.1.1]{Resolution}
implies (WF).

Let us write two direct consequences:

\begin{prop}
\label{prop:resolution-compactification}
Under (LR), for every $X\in\Sm_k$, there exists proper $Y\in\SmlSm_k$ such that
$Y^\circ\simeq X$.
\end{prop}
\begin{proof}
Combine Nagata compactification and (LR).
\end{proof}

\begin{prop}
\label{prop:resolution-embedded-compactification}
Under (LR) and (ER), a closed immersion $Z\to X$ of smooth schemes over
$k$ admits a smooth proper compactification $Y\in\SmlSm_k$ such that
$X\simeq Y^\circ$ and the closure of $Z$ in $Y$ is smooth and has strict
normal crossings with $\partial Y$.
\end{prop}
\begin{proof}
Apply (LR) and (ER) to the Nagata compactification of $X$.
\end{proof}

\begin{rmk}
\label{b}
The following table lists the results in
\cite{logDM,logSH,logslice,loghomotopy} that use resolution of
singularities directly, together with the assumptions or propositions
that suffice.
\begin{center}
\begin{tabular}{@{}l|l@{}}
\cite[Proposition~7.6.4]{logDM} & (LR) \\
\cite[Theorem~7.6.7]{logDM} & See Proposition~\ref{prop:resolution-admissible-equivalence}. \\
\cite[Proposition~8.2.1]{logDM} & (LR) \\
\cite[Proposition~8.2.12]{logDM} & Proposition~\ref{prop:resolution-compactification} \\
\cite[Theorem~8.2.13]{logDM} & Proposition~\ref{prop:resolution-compactification} \\
\cite[Theorem~8.2.17]{logDM} & Proposition~\ref{prop:resolution-compactification} \\
\cite[Proposition~3.6]{loghomotopy} & Proposition~\ref{prop:resolution-embedded-compactification} \\
\cite[\S\,2]{loghomotopy} & See Proposition~\ref{prop:resolution-proper-localization} and Definition~\ref{a}. \\
\cite[Proposition~3.7]{loghomotopy} & See Proposition~\ref{prop:resolution-nisnevich}. \\
\cite[Theorem~3.2.21]{logSH} & See Proposition \ref{prop:resolution-admissible-equivalence}. \\
\cite[Proposition~4.0.14]{logSH} & (LR) \\
\cite[Proposition~7.7.4]{logSH} & Proposition~\ref{prop:resolution-compactification} \\
\cite[Proposition~3.2]{logslice} & Proposition~\ref{prop:resolution-compactification}
\end{tabular}
\end{center}
Assuming (LR), (ER), and (WF), we can remove all the resolution of
singularities conditions in \cite{logDM,logSH,logslice,loghomotopy}.
\end{rmk}

Let $\Adm$ (resp.\ $\SmAdm$) denote the class of admissible blow-ups
(resp.\ admissible blow-ups along smooth centers).
By \cite[Proposition 7.6.4]{logDM} and Remark \ref{b},
$\Adm$ admits a calculus of right fractions in $\SmlSm_k$.
Recall the $\infty$-category
\[
\logH(k):=\Sh_{\sNis}(\SmlSm_k)[\SmAdm^{-1},\square^{-1}].
\]

\begin{prop}
\label{prop:resolution-admissible-equivalence}
Let $f\colon Y\to X$ be an admissible blow-up in $\SmlSm_k$. Under (LR) and (WF),
the morphism $Y\to X$ is an equivalence in $\logH(k)$.
\end{prop}
\begin{proof}
By \cite[Tag~081T]{Stacks} and (LR), there exists a projective admissible
blow-up $V\to X$ dominating $Y$. Then $V\to Y$ is a projective admissible
blow-up. Hence we reduce to the case where $f$ is projective. Then use
(WF) to finish the proof.
\end{proof}

\begin{prop}
\label{prop:resolution-proper-localization}
Under (LR), the restriction of the functor
\[
\omega\colon\SmlSm_k[\Adm^{-1}]\longrightarrow\Sm_k,
\qquad X\longmapsto X^\circ,
\]
to proper fs log schemes in $\SmlSm_k[\Adm^{-1}]$ is an equivalence.
\end{prop}
\begin{proof}
Proposition~\ref{prop:resolution-compactification} is what we need for
the proof of the claim in \cite[\S\,2]{loghomotopy}.
\end{proof}

\begin{df}
\label{a}
Assume (LR) and (WF). The quasi-inverse of the restriction of $\omega$
yields
\[
c\colon\Sm_k\longrightarrow\SmlSm_k[\Adm^{-1}],
\]
such that $c(Y^\circ)\simeq Y$ for proper $Y\in\SmlSm_k$.
Together with Proposition~\ref{prop:resolution-admissible-equivalence},
we obtain a functor $c\colon\Sm_k\to\logH(k)$.
\end{df}

\begin{prop}
\label{prop:resolution-nisnevich}
Let
\[
Q:=
\begin{tikzcd}
U' \ar[r] \ar[d] & X' \ar[d, "f"] \\
U \ar[r] & X
\end{tikzcd}
\]
be a Nisnevich distinguished square in $\Sm_k$. Then $c(Q)_+$ is
cartesian in $\logSH^\eff(k)$.
\end{prop}
\begin{proof}
We have a finite filtration
\[
\varnothing=:Z_n\hookrightarrow\cdots\hookrightarrow
Z_0:=(X\setminus U)_{\red}
\]
such that each $Z_i\setminus Z_{i+1}$ is smooth. Put
$Z_i':=X'\times_X Z_i$. It suffices to show the claim for each square in
\[
\begin{tikzcd}
X'\setminus Z_0' \ar[r, hook] \ar[d] &
X'\setminus Z_1' \ar[r, hook] \ar[d] &
\cdots \ar[r, hook] &
X'\setminus Z_n' \ar[d] \\
X\setminus Z_0 \ar[r, hook] &
X\setminus Z_1 \ar[r, hook] &
\cdots \ar[r, hook] &
X\setminus Z_n.
\end{tikzcd}
\]
Hence we reduce to the case where $Z:=(X\setminus U)_{\red}$ is smooth.
The resolution of singularities assumption needed in the proof of
\cite[Proposition~3.6]{loghomotopy} is fulfilled by
Proposition~\ref{prop:resolution-embedded-compactification}. Hence we have
\[
\begin{aligned}
M\bigl(c(X)/c(X\setminus Z)\bigr)
&\simeq M\bigl(c(D_Z^{\A^1}X)/
  c(D_Z^{\A^1}X\setminus(Z\times\A^1))\bigr)\\
&\simeq M\bigl(c(N_ZX)/c(N_ZX\setminus Z)\bigr).
\end{aligned}
\]
We have similar equivalences for $Z\hookrightarrow X'$, using the
identification $X'\times_X Z\simeq Z$. Since $X'\to X$ is étale, we have
$N_ZX'\simeq N_ZX$, which finishes the proof.
\end{proof}

\bibliography{bib}\bibliographystyle{siam}

\begin{thebibliography}{10}

\bibitem{AHI25}
{\sc T.~Annala, M.~Hoyois, and R.~Iwasa}, {\em Algebraic cobordism and a {C}onner-{F}loyd isomorphism for algebraic {K}-theory}, J. Amer. Math. Soc., 38 (2025), pp.~243--289.

\bibitem{Resolution}
{\sc B.~Bhatt and J.~Koll{\'a}r}, {\em Resolutions}.
\newblock \url{https://www.math.ias.edu/~bhatt/resolutions/}, 2026.

\bibitem{logDM}
{\sc F.~Binda, D.~Park, and P.~A. {\O}stv{\ae}r}, {\em Triangulated categories of logarithmic motives over a field}, Ast{\'e}risque, 433 (2022).

\bibitem{logSH}
\leavevmode\vrule height 2pt depth -1.6pt width 23pt, {\em Logarithmic motivic homotopy theory}.
\newblock Preprint, \href{https://arxiv.org/pdf/2303.02729.pdf}{arXiv:2303.02729}, to appear in Mem. Am. Math. Soc., 2025.

\bibitem{logslice}
\leavevmode\vrule height 2pt depth -1.6pt width 23pt, {\em On the logarithmic slice filtration}, Geom. Topol., 29 (2025), pp.~2653--2693.

\bibitem{Chen}
{\sc X.~Chen}, {\em Logarithmic {S}uslin rigidity and comparisons of logarithmic motives}.
\newblock Preprint, \href{https://arxiv.org/pdf/2611.39983}{arXiv:2611.39983}, 2026.

\bibitem{CLStoric}
{\sc D.~Cox, J.~Little, and H.~Schenck}, {\em Toric Varieties}, Graduate studies in mathematics, American Mathematical Soc., 2011.

\bibitem{Hoy}
{\sc M.~Hoyois}, {\em Remarks on the motivic sphere without $\mathbb{A}^1$-invariance}.
\newblock Preprint, \href{https://arxiv.org/pdf/2410.16757}{arXiv:2410.16757}, 2024.

\bibitem{Hoy_Oberwolfach}
\leavevmode\vrule height 2pt depth -1.6pt width 23pt, {\em Homotopy invariance of the motivic sphere}, Oberwolfach Rep., 22 (2025), pp.~1955--1958.
\newblock In: Algebraic {$K$}-theory, Report No. 36/2025.

\bibitem{MV}
{\sc F.~Morel and V.~Voevodsky}, {\em {${\bf A}^1$}-homotopy theory of schemes}, Inst. Hautes \'{E}tudes Sci. Publ. Math., 90 (1999), pp.~45--143 (2001).

\bibitem{logSHF1}
{\sc D.~Park}, {\em Construction of logarithmic cohomology theories {I}}.
\newblock Preprint, \href{https://arxiv.org/pdf/2503.01043}{arXiv:2503.01043}, 2025.

\bibitem{loghomotopy}
\leavevmode\vrule height 2pt depth -1.6pt width 23pt, {\em On the log motivic stable homotopy groups}, Homology Homotopy Appl., 27 (2025), pp.~1--15.

\bibitem{logSHF2}
\leavevmode\vrule height 2pt depth -1.6pt width 23pt, {\em Construction of logarithmic cohomology theories. {II}: {On} {Chow} groups}, J. Algebra, 698 (2026), pp.~1--56.

\bibitem{Stacks}
{\sc S.~{P}roject {A}uthors}, {\em {S}tacks {P}roject}.
\newblock http://stacks.math.columbia.edu.

\bibitem{VoeICM}
{\sc V.~Voevodsky}, {\em {$\mathbf{A}^1$}-homotopy theory}, in Proceedings of the {I}nternational {C}ongress of {M}athematicians, {V}ol. {I} ({B}erlin, 1998), 1998, pp.~579--604.

\bibitem{zbMATH00963264}
{\sc J.~W{\l}odarczyk}, {\em Decomposition of birational toric maps in blow-ups and blow-downs}, Trans. Am. Math. Soc., 349 (1997), pp.~373--411.

\end{thebibliography}

\end{document}